\ifdefined\pdfminorversion\pdfminorversion=7\relax\fi
\RequirePackage{fix-cm}
\documentclass[hidelinks,onefignum,onetabnum]{siamart251216}
\usepackage{amsmath,amssymb,mathtools,mathrsfs,microtype}
\usepackage{algorithm,algpseudocode,booktabs,array,needspace}
\usepackage{graphicx,placeins,tabularx}
\usepackage{xurl}
\newsiamthm{assumption}{Assumption}
\newcommand{\M}{\mathcal M}
\newcommand{\Y}{\mathcal Y}
\newcommand{\ip}[2]{\langle #1,#2\rangle}
\newcommand{\norm}[1]{\lVert #1\rVert}
\newcommand{\dist}{\operatorname{dist}}

\newcommand{\co}{\operatorname{conv}}
\newcommand{\grad}{\operatorname{grad}}
\newcommand{\reach}{\operatorname{reach}}

\newcommand{\E}{\mathcal E}

\headers{A Single-Loop Projected Method for Manifold Minimax Problems}{B. Chen, K. Deng, and H. Wang}
\title{A Single-Loop Projected Method for Nonconvex--Concave Minimax Optimization on Compact Manifolds}
\author{Beier Chen\thanks{National University of Defense Technology, Changsha, China.}
\and Kangkang Deng\footnotemark[1]
\and Hongxia Wang\footnotemark[1]}
\hypersetup{pdftitle={A Single-Loop Projected Method for Nonconvex-Concave Minimax Optimization on Compact Manifolds},pdfauthor={Beier Chen, Kangkang Deng, Hongxia Wang}}
\begin{document}
\maketitle
\begin{abstract}
We study minimax problems in which the primal variable lies on a compact
embedded manifold and the smooth objective is concave in the dual
variable on a compact convex set. Our deterministic single-loop method keeps the
primal iterate and its regularization center on the manifold. Each
iteration evaluates the gradient of the objective once with respect
to each variable. For centers near the manifold and sufficiently
large primal regularization, we bound
the remaining primal objective gap by a constant times the squared
length of one projected gradient step. This controls the error in the
dual ascent step. We also bound the change in the Moreau envelope when
the updated center is projected back onto the manifold. Under block
Lipschitz bounds on the gradient of the objective, a stopping rule based
on step lengths and known problem bounds returns an
$\varepsilon$-game-stationary pair $(x,y)$ within $O(\varepsilon^{-3})$
iterations. At the same $x$, the gradient of the Moreau envelope of the constrained primal value
function has norm at most $\varepsilon$. We measure both residuals on the
unit circle and compare test accuracies in orthogonally constrained
neural-network training.
\end{abstract}
\section{Introduction}\label{sec:intro}
We study the smooth nonconvex--concave minimax problem
\begin{equation}\label{eq:problem}
 \min_{x\in\M}\phi(x),\qquad \phi(x)=\max_{y\in\Y}F(x,y),
\end{equation}
where $\M$ is a compact embedded manifold and $\Y$ is a compact convex
set. The objective may be nonconvex in $x$ on $\M$ and is concave in
$y$ for each $x\in\M$. Examples arise in fair principal component
analysis~\cite{FairPCA,ARPGDA}, projection-robust optimal
transport~\cite{PRW}, and orthogonally constrained neural-network
training~\cite{smMGDA}.

When $\M=\mathbb R^n$ or the primal feasible set is a closed convex
subset of $\mathbb R^n$, first-order methods for nonconvex--concave
minimax problems fall into two broad groups. Nested methods use an
inner loop to approximately solve a regularized saddle problem at each
outer iteration~\cite{ProxDIAG,MinimaxPPA}. Single-loop methods update
both variables directly. Examples include descent--ascent with different
primal and dual stepsizes~\cite{TTGDA}, extragradient
methods~\cite{EGDA,PDEG}, and methods that smooth the objective around
a moving center~\cite{SGDA,PSGDA,DSOGDA}.

For \eqref{eq:problem}, the manifold constraint prevents a direct
extension of many Euclidean methods. In particular, on a convex set,
adding a sufficiently large quadratic term makes a smooth primal
subproblem strongly convex. Together with dual concavity, this allows
one to exchange minimization and maximization in the regularized
problem. The same regularization need not give strong convexity on a
manifold.  Existing manifold methods differ in the structure they require. When
the objective is geodesically convex--concave, minimax theorems and
first-order methods give guarantees for finding a saddle
point~\cite{GeoSion,GeoFirstOrder,GeoAccelerated,GeoOptimism}. With a
nonconvex primal objective, some methods assume strong concavity in
$y$~\cite{RGDA} or linear coupling in $y$~\cite{ARPGDA,RADA}.
For general concave dual objectives, Xie and Li~\cite{MPGDA} keep the
primal iterates feasible. Their method takes $O(\varepsilon^{-3})$
outer iterations when each dual update solves a regularized maximization
problem, and $O(\varepsilon^{-4})$ outer iterations when it takes one
proximal gradient ascent step. Aybat, Hu, and Deng~\cite{smMGDA} use
a single loop and enforce the manifold constraint through an exact
penalty. Their primal iterates can lie outside $\M$.

We propose a projected descent--ascent method for \eqref{eq:problem}.
\begin{itemize}
\item \emph{A feasible single-loop algorithm.}
The method keeps every primal iterate on $\M$ and updates both variables
using only gradients and nearest-point projections. Even for a nonlinear
concave dual objective, one projected ascent step suffices to update the
dual variable.
\item \emph{Stationarity and iteration complexity.}
Within $O(\varepsilon^{-3})$ iterations, a computable stopping rule
returns an $\varepsilon$-game-stationary pair $(x,y)$ whose primal
component $x$ is also $\varepsilon$-optimization-stationary.
To our knowledge, this is the first such bound for a feasible single-loop
method on compact embedded manifolds under general dual concavity.
\item \emph{Saddle points of the regularized problem.}
We prove that the regularized problem has a global saddle point when the
center is sufficiently close to $\M$ and the regularization coefficient
is sufficiently large. For each fixed $y$, we establish quadratic growth
about the unique global primal minimizer on $\M$. Using this minimizer
as a reference, we bound the error in the subsequent dual gradient by
a constant times the length of one projected primal step.
\end{itemize}

Table~\ref{tab:manifold-comparison} compares representative deterministic
methods. Game stationarity (GS) concerns the first-order conditions for
the pair, and optimization stationarity (OS) concerns the primal value
function. Xie and Li~\cite{MPGDA} measure OS through an approximate
subdifferential at a nearby point. Theorem~\ref{thm:main} bounds the
envelope gradient at the returned primal iterate.

\begin{table}[htbp]
\caption{First-order methods for manifold minimax problems. Bounds are for
accuracy $\varepsilon$ under the assumptions of the cited result.
The third column indicates whether every primal iterate is feasible.}
\label{tab:manifold-comparison}
\centering
\footnotesize
\setlength{\tabcolsep}{3pt}
\renewcommand{\arraystretch}{1.15}
\begin{tabularx}{\linewidth}{@{}l >{\raggedright\arraybackslash}X c
  >{\raggedright\arraybackslash}p{.17\linewidth}
  >{\raggedright\arraybackslash}p{.22\linewidth}@{}}
\toprule
Method & Setting and update & $x_k\in\M$ & Criterion & Complexity \\
\midrule
RCEG~\cite{GeoSion}
 & Geodesically convex--concave, extragradient & Yes
 & Saddle gap & $O(\varepsilon^{-1})$ iterations \\
RGDA~\cite{RGDA}
 & Strongly concave in $y$, gradient steps & Yes
 & $\norm{\grad\phi(x)}$ & $O(\kappa^2\varepsilon^{-2})$ gradient evaluations \\
ARPGDA~\cite{ARPGDA}
 & Linear in $y$, projected ascent & Yes
 & Game residual & $O(\varepsilon^{-3})$ iterations \\
RADA~\cite{RADA}
 & Linear coupling in $y$, proximal ascent & Yes
 & GS and OS & $O(\varepsilon^{-3})$ iterations \\
\addlinespace
MPGDA-PA~\cite{MPGDA}
 & Concave in $y$, proximal ascent solve & Yes
 & GS and OS & $O(\varepsilon^{-3})$ outer iterations \\
MPGDA-PGA~\cite{MPGDA}
 & Concave in $y$, proximal gradient ascent & Yes
 & GS and OS & $O(\varepsilon^{-4})$ outer iterations \\
sm-MGDA~\cite{smMGDA}
 & Concave in $y$, exact penalty & No
 & Feasibility and game residuals
 & $\widetilde O(\varepsilon^{-4})$ gradient evaluations \\
sm-MGDA~\cite{smMGDA}
 & Dual Tikhonov term and exact penalty & No
 & Feasibility and game residuals
 & $O(\varepsilon^{-3})$ iterations$^{*}$ \\
\midrule
\textbf{This work}
 & Smooth, concave in $y$, projected gradient steps & Yes
 & GS and envelope OS at the same $x$
 & $O(\varepsilon^{-3})$ iterations \\
\bottomrule
\end{tabularx}
\par\smallskip
\begin{minipage}{\linewidth}\footnotesize
In RGDA, $\kappa$ is the dual condition number, and the bound assumes
an initial dual maximizer.
$^{*}$The bound in \cite[Remark~11]{smMGDA} uses a dual regularization
coefficient proportional to $\varepsilon$ and the initialization
specified in its Theorem~2.
\par Each iteration of our method evaluates $\nabla_x F$ and $\nabla_y F$
once each and projects twice onto each feasible set.
\end{minipage}
\end{table}
\section{Problem formulation and preliminaries}\label{sec:problem}
\begin{assumption}\label{ass:main}
The primal set $\M\subset\mathbb R^n$ is a nonempty compact $C^2$ embedded
manifold without boundary, equipped with the induced metric. A known
constant $\rho$ satisfies $0<\rho<\reach(\M)$. The dual set
$\Y\subset\mathbb R^m$ is nonempty, compact, and convex, with diameter $D$.
The function $F$ has a continuously differentiable ambient extension to a
convex neighborhood of $\co(\M)\times\Y$. Write $F_x=\nabla_x F$ and
$F_y=\nabla_y F$ for the ambient gradients with respect to $x$ and $y$.
We assume that $F_x$ is $L_x$-Lipschitz in $x$, $F_y$ is $L_y$-Lipschitz in $y$,
and both cross Lipschitz constants are at most $L_{xy}$. A known positive bound $G$
satisfies $\norm{F_x(x,y)}\le G$ on this neighborhood. For every $x\in\M$,
$F(x,\cdot)$ is concave on $\Y$.
\end{assumption}
All derivative bounds are uniform and may be taken on a bounded convex
neighborhood. The reach of $\M$ is the supremum of the radii for which
every ambient point at smaller distance from $\M$ has a unique nearest
point on $\M$. A compact $C^2$ embedded manifold has positive reach.
The method uses the lower bound $\rho$ and upper bounds for
$L_x,L_y,L_{xy},G,D$ to choose its parameters and test for stationarity.

All distances are Euclidean distances in the ambient space. Let $P_{T_x\M}$ be
orthogonal projection onto $T_x\M$ and write $\grad F=P_{T_x\M}F_x$.
For a closed convex set $C$, use
$N_C(a)=\{n:\ip n{w-a}\le0\text{ for all }w\in C\}$.
We count evaluations of $F_x$ and $F_y$ separately, as well as calls to
the nearest-point projections $\Pi_\M$ and $\Pi_\Y$. The arguments of
$\Pi_\M$ in the algorithm lie within the reach of $\M$.

\paragraph{Regularization and stationarity}
For a center $z$ and a coefficient $R>0$, write the regularized
objective and its dual and primal values as in smoothed GDA~\cite{SGDA},
\begin{equation}\label{eq:regularized-functions}
\begin{split}
 K(x,z;y)&=F(x,y)+\tfrac R2\norm{x-z}^2,\\
 d(y,z)&=\min_{x\in\M}K(x,z;y),\qquad
 P(z)=\min_{x\in\M}\max_{y\in\Y}K(x,z;y).
\end{split}
\end{equation}
For fixed $z$, $d(\cdot,z)$ is the dual function of the regularized
problem. Its primal value
\begin{equation}\label{eq:Phi-definition}
 P(z)=\min_{x\in\M}\{\phi(x)+\tfrac R2\norm{x-z}^2\},
 \qquad z\in\mathbb R^n,
\end{equation}
is the Moreau envelope of $\phi+\iota_\M$ in the ambient space, where
$\iota_\M$ is the indicator of $\M$. Compactness gives minimizers for
both $d(y,z)$ and $P(z)$. We denote them by $x(y,z)$ and $x^*(z)$
in the neighborhood where Lemmas~\ref{lem:response} and~\ref{lem:envelope}
establish uniqueness.

An $\varepsilon$-game-stationary (GS) pair is a feasible pair satisfying
\begin{equation}\label{eq:GS}
 \norm{\grad F(x,y)}\le\varepsilon,
 \qquad
 \dist(0,-F_y(x,y)+N_\Y(y))\le\varepsilon.
\end{equation}
A feasible center $z\in\M$ is $\varepsilon$-optimization-stationary (OS)
if $\norm{\nabla P(z)}\le\varepsilon$. For the fixed sufficiently large
$R$ specified below, Lemma~\ref{lem:envelope} proves uniqueness of $x^*(z)$
and differentiability of $P$ on a neighborhood of $\M$, with
\begin{equation}\label{eq:envelope-gradient}
 \nabla P(z)=R(z-x^*(z)).
\end{equation}
For fixed $R$, this criterion is equivalent, up to the factor $R$ in
the tolerance, to the proximal-displacement criterion in the extended
version of~\cite[Definition~3.5]{SGDA} and in~\cite[Definition~2.1(iii)]{DSOGDA}.
If $\norm{\nabla P(z)}\le\varepsilon$ and $r=x^*(z)$, then
$\norm{z-r}\le\varepsilon/R$. The optimality condition for the proximal
subproblem gives $R(z-r)\in\partial(\phi+\iota_\M)(r)$, where $\partial$
denotes the limiting subdifferential.
\section{Algorithm and complexity}\label{sec:algorithm}
At center $z_k$, the method approximates the regularized saddle problem
in \eqref{eq:regularized-functions}. It takes a projected primal gradient
step at an extrapolated dual point, takes a dual ascent step there using
the new primal iterate, and moves the center toward that iterate.

\subsection{Projected momentum descent--ascent}
Choose the primal regularization coefficient $R$ and inverse dual
stepsize $S$ so that
\begin{equation}\label{eq:main-curvatures}
 R\ge\max\{32L_x,\,2L_x+70G/\rho\},\qquad
 S\ge L_y+8L_{xy}^2/R,\qquad S>0.
\end{equation}
Fix $0<b\le2^{-14}$. For a run with $T\ge2$, set
\begin{equation}\label{eq:momentum-parameters}
 \theta=1-T^{-1},\qquad \gamma=b/T.
\end{equation}
The gradient stepsizes $R^{-1}$ and $S^{-1}$ can be chosen from the
problem bounds. The choice of $T$, held fixed during a run, determines
both the dual momentum and the fraction $\gamma$ of the step toward the
new primal iterate.

\begin{algorithm}[H]
\caption{Projected momentum descent--ascent}\label{alg:main}
\begin{algorithmic}[1]
\Require $x_0=z_0\in\M$, $y_{-1}=y_0\in\Y$; $R,S,b,T,\theta,\gamma$ as above.
\For{$k=0,1,2,\ldots$}
\State $v_k=\Pi_\Y(y_k+\theta(y_k-y_{k-1}))$.
\State $x_{k+1}=\Pi_\M(z_k-R^{-1}F_x(x_k,v_k))$.
\State $y_{k+1}=\Pi_\Y(v_k+S^{-1}F_y(x_{k+1},v_k))$.
\State $z_{k+1}=\Pi_\M(z_k+\gamma(x_{k+1}-z_k))$.
\EndFor
\end{algorithmic}
\end{algorithm}

The identity $x-R^{-1}K_x(x,z;y)=z-R^{-1}F_x(x,y)$ gives the primal
update in Algorithm~\ref{alg:main}. An exact ascent step on
$d(\cdot,z_k)$ would evaluate $F_y$ at $x(v_k,z_k)$, the minimizer
of the regularized primal subproblem. The algorithm uses $x_{k+1}$
for this evaluation. It also uses $x_{k+1}$ in place of $x^*(z_k)$
in the envelope gradient \eqref{eq:envelope-gradient}, then projects
the relaxed center update onto $\M$. On spheres and Stiefel manifolds,
the nearest-point projection onto $\M$ has a closed form~\cite{AMS}.

\subsection{Stationarity complexity}
Theorem~\ref{thm:main} measures both kinds of stationarity at the
generated primal iterate. In particular, its OS bound concerns
$x_{k+1}$, while the concave-dual result for doubly smoothed
optimistic GDA~\cite[Theorem~2.3(i)]{DSOGDA} gives an OS bound at
the moving center. For the returned pair we use the joint residual
\[
\mathcal R_k=\max\left\{\begin{aligned}
 &\norm{\grad F(x_{k+1},y_{k+1})},\quad\norm{\nabla P(x_{k+1})},\\
 &\dist(0,-F_y(x_{k+1},y_{k+1})+N_\Y(y_{k+1}))
 \end{aligned}\right\}.
\]
Evaluating the OS residual in this expression would require
$x^*(x_{k+1})$. To decide when to stop using quantities from the
iteration, we maintain a scalar bound $B_k$ on the primal and dual
approximation errors, including the contribution from momentum.
Its update at the old center gives $B_{k+\frac12}$.
Adding the squared distance from the new primal iterate to that center
gives $Q_k$. Lemma~\ref{lem:polish} proves $\mathcal R_k^2\le CQ_k$,
with $C$ from \eqref{eq:constants}. Initialize
\begin{equation}\label{eq:local-init}
\begin{split}
 B_0=5\biggl[&\frac{\norm{F_x(x_0,y_0)}^2}{2(R-L_x)}+D\norm{F_y(x_0,y_0)}\\
 &+\frac{2DL_{xy}\norm{F_x(x_0,y_0)}}{R-L_x}\biggr]+2SD^2.
\end{split}
\end{equation}
After each iteration compute
\begin{equation}\label{eq:observer}
\begin{split}
 B_{k+\frac12}&=\left(1-\frac1{5T}\right)B_k+\frac{2SD^2}{T^3},\\
 B_{k+1}&=\left(\sqrt{B_{k+\frac12}}+4\sqrt R\norm{z_{k+1}-z_k}\right)^2,\\
 Q_k&=\norm{x_{k+1}-z_k}^2+B_{k+\frac12}.
\end{split}
\end{equation}
For a target accuracy $\varepsilon>0$, stop at the first iteration $k$ for which
$CQ_k\le\varepsilon^2$ and return
\begin{equation}\label{eq:terminal-output}
 (x,y)=(x_{k+1},y_{k+1}).
\end{equation}
\begin{theorem}[Stationarity complexity]\label{thm:main}
Under Assumption~\ref{ass:main}, take $R,S$ as in
\eqref{eq:main-curvatures}, $0<b\le2^{-14}$, and
$\theta=1-T^{-1}$, $\gamma=b/T$. Algorithm~\ref{alg:main} is well
defined for every $T\ge2$. Put
$\Delta_0=\phi(x_0)-\min_\M\phi+B_0$.
Then the following statements hold with $C$ from \eqref{eq:constants},
which is independent of $T$, $N$, and the target accuracy.
\begin{enumerate}
\item \emph{Fixed iteration budget.} For every $N\ge1$,
\begin{equation}\label{eq:budget-bound}
 \min_{0\le k<N}\mathcal R_k^2
 \le C^2\left(\frac{T\Delta_0}{N}+\frac1{T^2}\right).
\end{equation}
Consequently, for $0<\varepsilon\le1$, choosing
$T=\Theta(\varepsilon^{-1})$ and $N=\Theta(\varepsilon^{-3})$
with sufficiently large factors gives an $\varepsilon$-GS pair
$(x_{k+1},y_{k+1})$ with $\varepsilon$-OS primal component $x_{k+1}$
for some $k<N$.
\item \emph{Stopping at a prescribed accuracy.} For $\varepsilon>0$, choose
\begin{equation}\label{eq:firsthit-T}
 T=\max\{2,2C/\varepsilon\},\qquad
 \theta=1-T^{-1},\qquad\gamma=b/T.
\end{equation}
The stopping rule \eqref{eq:observer}--\eqref{eq:terminal-output}
returns an $\varepsilon$-GS pair $(x,y)$ with $\norm{\nabla P(x)}\le\varepsilon$
within
\begin{equation}\label{eq:firsthit-N}
 N_* =\max\left\{1,\left\lceil
 \frac{2C^2T\Delta_0}{\varepsilon^2}\right\rceil\right\}
\end{equation}
iterations. For fixed problem data this is $O(\varepsilon^{-3})$.
A run of $N$ iterations, including initialization, uses at most
$N+1$ evaluations of $F_x$, $N+1$ evaluations of $F_y$, and $2N$ projections onto
each of $\M$ and $\Y$.
\end{enumerate}
\end{theorem}
The $T^{-2}$ term in \eqref{eq:budget-bound} decreases as $T$ grows,
while the center step $b/T$ becomes smaller. Taking $T$ proportional
to $\varepsilon^{-1}$ balances the two terms when $N$ is proportional
to $\varepsilon^{-3}$.

For a separate check of the GS residuals, evaluate $F_x$ and $F_y$
at the returned pair $(x^+,y^+)$. Tangent projection gives the primal
residual. The dual step provides the normal vector
$n=F_y(x^+,v)-S(y^+-v)\in N_\Y(y^+)$, so
$\norm{F_y(x^+,y^+)-n}$ bounds the dual residual from above.
\section{Convergence analysis}\label{sec:analysis}
The dual update uses $F_y(x_{k+1},v_k)$, so its accuracy depends on how
closely $x_{k+1}$ approximates the regularized minimizer $x(v_k,z_k)$.
The center update moves toward that same $x_{k+1}$ and projects the
result onto $\M$. Section~\ref{sec:geometry} bounds the errors in
these two updates. Section~\ref{sec:tracking} uses the bounds to
estimate the change in the potential and prove Theorem~\ref{thm:main}.

\subsection{Geometry of the regularized problems}\label{sec:geometry}
For sets of positive reach, the projection is locally Lipschitz and normal
displacements satisfy a quadratic bound~\cite{Federer,BLW}. Related
three-point inequalities for regularized minimization on such sets appear
in~\cite[Lemmas~3.1 and~3.3]{DDS}. The Lipschitz bound will give a
contraction for the projected primal step. The normal bound will give
quadratic growth at its fixed point. Specifically, for $p,a\in\M$ and
$n\perp T_p\M$,

\begin{equation}\label{eq:normal}
 |\ip n{a-p}|\le\frac{\norm n}{2\rho}\norm{a-p}^2.
\end{equation}
Nearest projection is $2$-Lipschitz on the closed tubular
neighborhood of radius $\rho/2$. To verify these facts, compare the squared
distances from $p+t\nu$ to $p$ and $a$, where $\nu$ is a unit normal and
$0<t<\rho$. The normal-tube property~\cite{Federer,BLW}, followed by
$t\uparrow\rho$ and replacement of $\nu$ by $-\nu$, gives
\eqref{eq:normal}. For nearest-point decompositions $u=p+n$ and $v=a+n'$,
this inequality gives
\[
 \ip{u-v}{p-a}\ge
 \left(1-\frac{\max\{\norm n,\norm{n'}\}}\rho\right)\norm{p-a}^2,
\]
which proves the projection bound.

\begin{lemma}[Quadratic growth and uniqueness]\label{lem:response}
Suppose $\dist(z,\M)\le32G/R$ and $y\in\Y$. The map
\begin{equation}\label{eq:responses}
 T_{y,z}(x)=\Pi_\M(z-R^{-1}F_x(x,y)),\qquad x\in\M,
\end{equation}
is a contraction with factor $2L_x/R\le1/16$. Its unique fixed point is
the unique global minimizer $x(y,z)$ of $K(\cdot,z;y)$, and
\begin{equation}\label{eq:growth}
 \frac R4\norm{x-x(y,z)}^2
 \le K(x,z;y)-d(y,z)
 \le\frac{3R}{4}\norm{x-x(y,z)}^2
 \quad(x\in\M).
\end{equation}
One primal step $x^+=T_{y,z}(x)$ satisfies
\begin{equation}\label{eq:primal-descent}
 K(x^+,z;y)-K(x,z;y)\le-\frac R4\norm{x^+-x}^2
\end{equation}
and the error estimate
\begin{equation}\label{eq:posterior}
 K(x^+,z;y)-d(y,z)\le\frac R{300}\norm{x^+-x}^2.
\end{equation}
\end{lemma}
\begin{proof}
Every projection argument in \eqref{eq:responses} has distance at most
$33G/R<\rho/2$ from $\M$. The projection bound and Lipschitz continuity
of $F_x$ give the asserted contraction on all of $\M$. Since $\M$ is
complete, the contraction mapping theorem gives a unique fixed point $r$.
The triangle inequality also gives
\begin{equation}\label{eq:near}
 \norm{T_{y,z}(x)-z}\le\dist(z,\M)+2G/R.
\end{equation}
At $r$, projection optimality implies
$n=F_x(r,y)+R(r-z)\perp T_r\M$, with $\norm n\le35G$.
Ambient Taylor inequalities and \eqref{eq:normal} imply
\[
 \frac{R-L_x-35G/\rho}{2}\norm{x-r}^2
 \le K(x,z;y)-K(r,z;y)
 \le\frac{R+L_x+35G/\rho}{2}\norm{x-r}^2.
\]
By \eqref{eq:main-curvatures}, the lower coefficient is at least $R/4$
and the upper coefficient is at most $3R/4$. Thus $r$ is the unique
global minimizer, and \eqref{eq:growth} holds. For the primal step,
$n^+=F_x(x,y)+R(x^+-z)\perp T_{x^+}\M$ and $\norm{n^+}\le35G$.
Expanding the quadratic term and using the upper Taylor bound at $x$
and \eqref{eq:normal} at $x^+$ gives
\[
 K(x^+,z;y)-K(x,z;y)
 \le-\frac{R-L_x-35G/\rho}{2}\norm{x^+-x}^2,
\]
which proves \eqref{eq:primal-descent}. Contraction gives
$\norm{x^+-r}\le\norm{x^+-x}/15$. Substituting this bound into the
upper inequality in \eqref{eq:growth} proves \eqref{eq:posterior}.
\end{proof}

The neighborhood condition restricts the center $z$. For each such
center, \eqref{eq:growth} compares the minimizer with every $x\in\M$.
Uniqueness for fixed $y$ lets us differentiate $d(\cdot,z)$. Its
maximizers then give saddle points of the regularized problem.

\begin{lemma}[Regularized saddle points and value functions]\label{lem:envelope}
For centers in the preceding neighborhood, the solution mapping satisfies
\begin{equation}\label{eq:sensitivity}
 \norm{x(y,z)-x(w,z')}
 \le2\norm{z-z'}+\frac{2L_{xy}}R\norm{y-w}.
\end{equation}
The function $d(\cdot,z)$ is concave and differentiable, with
\begin{equation}\label{eq:dual-gradient}
 \nabla_y d(y,z)=F_y(x(y,z),y),\qquad
 \nabla_z d(y,z)=R(z-x(y,z)).
\end{equation}
Its dual gradient is Lipschitz with constant at most
$L_y+2L_{xy}^2/R\le S$. For any maximizer $y^*$ of $d(\cdot,z)$,
$(x(y^*,z),y^*)$ is a saddle point of $K$. Consequently
\begin{equation}\label{eq:regularized-duality}
 P(z)=\max_{y\in\Y}d(y,z),\qquad x^*(z)=x(y^*,z).
\end{equation}
All dual maximizers give the same unique primal point $x^*(z)$. The envelope
gradient is \eqref{eq:envelope-gradient} and is $3R$-Lipschitz on this
neighborhood. In addition,
\begin{equation}\label{eq:distance}
 \norm{x(y,z)-x^*(z)}^2\le\frac4R[P(z)-d(y,z)].
\end{equation}
\end{lemma}
\begin{proof}
Add the two lower growth inequalities at $x(y,z)$ and $x(w,z)$.
The quadratic terms cancel. Integrating the difference of the two dual
derivatives along the segment from $y$ to $w$ bounds the remaining term by
$L_{xy}\norm{x(y,z)-x(w,z)}\norm{y-w}$.
Thus the dual sensitivity constant is $2L_{xy}/R$.
For two centers with the same $y$, the same comparison gives
\[
 \tfrac R2\norm{x(y,z)-x(y,z')}^2
 \le R\ip{z-z'}{x(y,z)-x(y,z')}.
\]
Combining these estimates proves \eqref{eq:sensitivity}.
As an infimum of concave functions of $y$, $d(\cdot,z)$ is concave.
Evaluating each objective at the other minimizer and taking difference
quotients gives \eqref{eq:dual-gradient}. At a boundary point of $\Y$
we take derivatives along feasible segments. Combining
\eqref{eq:sensitivity} with the block Lipschitz bounds for $F_y$
gives the claimed Lipschitz constant for $\nabla_y d$.

Compactness gives a maximizer $y^*$ of $d$. Its optimality condition is
\[
 \ip{F_y(x(y^*,z),y^*)}{y-y^*}\le0\qquad(y\in\Y).
\]
Concavity gives maximality in $y$, and Lemma~\ref{lem:response} gives
global minimality in $x$. Thus
\[
 K(x(y^*,z),z;y)\le K(x(y^*,z),z;y^*)\le K(x,z;y^*)
 \quad(x\in\M,\ y\in\Y).
\]
The saddle inequalities prove \eqref{eq:regularized-duality}.
Since $\phi(x)\ge F(x,y^*)$, quadratic growth at $x^*(z)$ gives
\[
 \phi(x)+\tfrac R2\norm{x-z}^2-P(z)
 \ge\tfrac R4\norm{x-x^*(z)}^2.
\]
Hence $x^*(z)$ is unique. Adding this growth at two centers gives
$\norm{x^*(z)-x^*(z')}\le2\norm{z-z'}$.
Comparing the minimum values proves \eqref{eq:envelope-gradient}, and
the sensitivity bound gives the constant $3R$. At a center on the
boundary of the stated neighborhood, compactness and uniqueness imply
that minimizers at approaching ambient centers converge to $x^*(z)$.
The same value comparison therefore gives the ambient derivative there.
Finally $K(x^*(z),z;y)-d(y,z)\le P(z)-d(y,z)$ and
\eqref{eq:growth} prove \eqref{eq:distance}.
\end{proof}

The center condition in \eqref{eq:regularized-duality} matters even on
the unit sphere. Take $\M$ to be the unit sphere, $\Y$ the closed unit
ball, and $F(x,y)=\ip{x}{y}$. The original min--max and max--min values
are $1$ and $0$. For $z\in\M$ and $R>1$, $(z,z)$ is a global saddle
point of $K$, since $K(z,z;y)\le1$ and
$K(x,z;z)=1+(R-1)(1-\ip{x}{z})\ge1$. At $z=0$, the quadratic term is
constant on the sphere and the duality gap persists.

In Algorithm~\ref{alg:main}, the relaxed center lies on the chord
joining $z$ and $x^+$. To estimate the envelope at the projected
center, we need the distance from this chord point to $\M$.

\begin{lemma}[Center projection]\label{lem:center-projection}
Let $z,x^+\in\M$, $s=\norm{x^+-z}\le2G/R$, and
$0<\gamma\le1/6$. The projection of $w=z+\gamma(x^+-z)$ onto $\M$
is unique. Writing $z^+=\Pi_\M(w)$, we have
\begin{equation}\label{eq:center-projection}
 \norm{w-z^+}\le\gamma s^2/\rho,\qquad
 \norm{z^+-z}\le2\gamma s.
\end{equation}
The segments joining $z,w,z^+$ lie in the neighborhood
$\{a:\dist(a,\M)\le2G/R\}$.
\end{lemma}
\begin{proof}
Since $s\le2G/R<\rho$, we have $\dist(w,\M)\le\gamma s<\rho/2$,
so $z^+$ is unique. Put $a=\norm{w-z^+}$. For $a>0$, apply
\eqref{eq:normal} at $z^+$ to $z$ and $x^+$, with normal vector
$w-z^+$. Taking their convex combination gives
\[
 2\rho a\le(1-\gamma)\norm{z-z^+}^2
             +\gamma\norm{x^+-z^+}^2
          =a^2+\gamma(1-\gamma)s^2.
\]
Since $a<\rho$, this yields $a\le\gamma s^2/\rho$. The same bound
holds for $a=0$, and the triangle inequality gives
$\norm{z^+-z}\le\gamma s+a\le2\gamma s$.
The ball of radius $2\gamma s$ about $z$ contains all three points and
the segments joining them. Its radius is at most $2G/(3R)$,
which proves the neighborhood claim.
\end{proof}

The projection therefore contributes at most $4G\gamma s^2/\rho$ to
the change in $P$, since $\norm{\nabla P}\le4G$ along the correction
segment, as shown in Lemma~\ref{lem:center}. This term is of the same
order in $s$ as the decrease from moving the center.
\subsection{Potential descent and iteration complexity}\label{sec:tracking}
The potential used in smoothed GDA~\cite{SGDA} separates the envelope
value from the primal and dual value errors,
\begin{equation}\label{eq:sgda-potential}
 K(x,z;y)-2d(y,z)+2P(z)
 =P(z)+[K(x,z;y)-d(y,z)]+[P(z)-d(y,z)].
\end{equation}
Write the primal error and the sum of the two value errors as
\begin{equation}\label{eq:gap}
 e_z(x,y)=K(x,z;y)-d(y,z),\qquad
 A(x,y,z)=e_z(x,y)+P(z)-d(y,z)\ge0.
\end{equation}
Quadratic growth and \eqref{eq:distance} give
\begin{equation}\label{eq:combined-distance}
 \norm{x-x^*(z)}^2\le8A(x,y,z)/R.
\end{equation}
Thus the two gaps control the error in the direction used to move the
center. The dual extrapolation also depends on the displacement $y-y^-$.
To see which distances enter the estimate, write $v^{\rm raw}=
y+(1-T^{-1})(y-y^-)$ and $u=Ty-(T-1)y^-$. When we compare the ascent
step with $q=(1-T^{-1})y+T^{-1}w$ for $w\in\Y$, the identity
$T(q-v^{\rm raw})=w-u$ gives a squared distance to $w$. Comparing
the same step with $q=y$ gives a squared distance between successive
dual iterates. These comparisons lead to
\begin{equation}\label{eq:potential-construction}
\begin{split}
 U_z={}&e_z(x,y)+\max_{w\in\Y}\left\{d(w,z)-d(y,z)
             +\frac{S}{2T^2}\norm{u-w}^2\right\}+\frac{SD^2}{T^2},\\
 W_z={}&A(x,y,z)+\frac S2\norm{y-y^-}^2.
\end{split}
\end{equation}
The estimate for $U_z$ contains a positive multiple of
$\norm{y-y^-}^2$. The estimate for $W_z$ contains a negative multiple
of the same quantity. In Lemma~\ref{lem:frozen}, adding four times
the second estimate to the first absorbs the positive term. This gives
the error measure $\E_z=U_z+4W_z$, or equivalently
\begin{equation}\label{eq:energies}
\begin{split}
 \E_z(x,y,y^-)={}&5A(x,y,z)+2S\norm{y-y^-}^2+\frac{SD^2}{T^2}\\
 &+\max_{w\in\Y}\left\{d(w,z)-P(z)
 +\frac{S}{2T^2}\norm{Ty-(T-1)y^--w}^2\right\}.
\end{split}
\end{equation}
Choosing a maximizer of $d(\cdot,z)$ shows that the maximum in
\eqref{eq:energies} is nonnegative, so $A\le\E_z$.
Maximizing over $w$ permits the comparison point to vary with $z$.
The offset $SD^2/T^2$ bounds the diameter terms that arise when we
change centers in Lemma~\ref{lem:transport}.

The full potential combines the primal error, the dual error and
momentum, and the envelope value at the current center,
\begin{equation}\label{eq:full-potential}
\begin{split}
 \mathscr L_z(x,y,y^-)&=P(z)+\E_z(x,y,y^-)\\
 &=\underbrace{5e_z(x,y)}_{\text{primal error}}
 +\underbrace{\bigl[\E_z(x,y,y^-)-5e_z(x,y)\bigr]}_{\text{dual error and momentum}}
 +\underbrace{P(z)}_{\text{envelope value}}.
\end{split}
\end{equation}
The dual-error term is nonnegative and independent of $x$.
To bound the change in this potential over an iteration, we first hold
the center fixed and estimate how the primal and dual steps change
$\E_z$. Moving the center then changes both $P$ and $\E_z$.
Combining these estimates gives a one-step bound with a remainder of
order $T^{-3}$.

\paragraph{Primal approximation}
Fix a center with $\dist(z,\M)\le32G/R$ and write $e(x,y)=e_z(x,y)$
and $h(y)=-d(y,z)$. For $v\in\Y$ and $x^+=T_{v,z}(x)$,
\eqref{eq:dual-gradient} and \eqref{eq:growth} give
\[
 \norm{F_y(x^+,v)-\nabla_y d(v,z)}
 \le L_{xy}\norm{x^+-x(v,z)}
 \le 2L_{xy}\sqrt{e(x^+,v)/R}.
\]
The next lemma uses the one-step bound \eqref{eq:posterior} to control
this approximation throughout the dual update.

\begin{lemma}[Primal descent and an inexact dual bound]\label{lem:primal-model}
Let $v\in\Y$ and $x^+=T_{v,z}(x)$.
Define the affine function
\[
 \ell(w)=-K(x^+,z;v)-\ip{F_y(x^+,v)}{w-v}.
\]
For every $w\in\Y$,
\begin{equation}\label{eq:raw-model}
 h(w)+e(x^+,w)
 \le\ell(w)+\tfrac S2\norm{w-v}^2+4e(x^+,v).
\end{equation}
For the preceding dual iterate $y\in\Y$, put $a=h(y)-\ell(y)$. Then
$a\ge e(x^+,y)\ge0$ and
\begin{equation}\label{eq:model}
 h(w)+e(x^+,w)
 \le\ell(w)+\tfrac S2\norm{w-v}^2+\tfrac18[a+e(x,y)].
\end{equation}
\end{lemma}
\begin{proof}

Concavity gives $\ell(w)\le-K(x^+,z;w)=h(w)-e(x^+,w)$.
Moreover, the dual gradient formula and quadratic growth imply
\[
 \norm{\nabla_y e(x^+,w)}
 \le L_{xy}\norm{x^+-x(w,z)}
 \le\frac{2L_{xy}}{\sqrt R}\sqrt{e(x^+,w)}.
\]
Integrate the derivative of $\sqrt{e+\zeta}$ on the feasible segment
from $v$ to $w$, and let $\zeta\downarrow0$. This gives
\[
 e(x^+,w)\le2e(x^+,v)+\frac{2L_{xy}^2}{R}\norm{w-v}^2.
\]
Since $h(w)+e(x^+,w)=-K(x^+,z;w)+2e(x^+,w)$, the upper Taylor bound
for $-K(x^+,z;\cdot)$ gives \eqref{eq:raw-model} using
$S\ge L_y+8L_{xy}^2/R$.

For the refined bound, use \eqref{eq:posterior}. Quadratic growth at $x(y,z)$ yields
\[
 \norm{x^+-x}^2\le\frac8R\bigl[e(x^+,y)+e(x,y)\bigr]
 \le\frac8R[a+e(x,y)].
\]
Consequently $e(x^+,v)\le(2/75)[a+e(x,y)]$. Substitution into
\eqref{eq:raw-model}, with $8/75<1/8$, proves \eqref{eq:model}.
\end{proof}

\paragraph{Dual ascent with momentum}
Write $y^+=\Pi_\Y(v+S^{-1}F_y(x^+,v))$. The projection inequality gives,
for every $q\in\Y$,
\begin{equation}\label{eq:dual-projection}
 \ell(y^+)-\ell(q)\le\tfrac S2
 \bigl(\norm{q-v}^2-\norm{q-y^+}^2-\norm{y^+-v}^2\bigr).
\end{equation}
Adding \eqref{eq:raw-model} at $y^+$ and taking $q=v$
gives $d(y^+,z)-d(v,z)\ge S\norm{y^+-v}^2/2-3e(x^+,v)$.
To include momentum, we use \eqref{eq:model} and two choices of $q$.
A convex combination of $y$ and $w$ controls dual progress, and $q=y$
controls the change in the dual iterate.

\begin{lemma}[Potential estimate at a fixed center]\label{lem:frozen}
Let $T\ge2$, $x\in\M$, $y,y^-\in\Y$, and
$\dist(z,\M)\le32G/R$. Perform the first three updates of
Algorithm~\ref{alg:main} with $z$ fixed. Write
$\E=\E_z(x,y,y^-)$ and $\E^+=\E_z(x^+,y^+,y)$. Then
\begin{equation}\label{eq:frozen}
 \E^+\le\left(1-\frac1{5T}\right)\E+\frac{2SD^2}{T^3}.
\end{equation}
\end{lemma}
\begin{proof}
Use $\ell,a$ from Lemma~\ref{lem:primal-model}. Within this proof define
\begin{align}\label{eq:local-potentials}
 u&=Ty-(T-1)y^-,\qquad
 V(w)=T^2[h(y)-h(w)+e(x,y)]+\tfrac S2\norm{u-w}^2,\\
 U&=U_z=T^{-2}\max_{w\in\Y}V(w)+SD^2/T^2,\nonumber\\
 W&=W_z=A(x,y,z)+\tfrac S2\norm{y-y^-}^2.\nonumber
\end{align}
Their updated versions use $(x^+,y^+,y)$ at the same center.
Expansion gives $\E=U+4W$, and comparison with a minimizer of $h$ gives
\begin{equation}\label{eq:positive}
 0\le A\le T^{-2}\max_wV(w)\le U,\qquad
 \E\le5U+2S\norm{y-y^-}^2.
\end{equation}

\emph{Dual progress.} Put $v^{\rm raw}=y+\theta(y-y^-)$,
$v=\Pi_\Y(v^{\rm raw})$, and $u^+=Ty^+-(T-1)y$.
For $w\in\Y$, choose $q=(1-1/T)y+w/T\in\Y$ in
\eqref{eq:dual-projection}. The extrapolation projection gives
\[
 \norm{q-v}^2\le\norm{q-v^{\rm raw}}^2-\norm{v-v^{\rm raw}}^2.
\]
Use $T(q-v^{\rm raw})=w-u$, $T(q-y^+)=w-u^+$, and
$T^2\ell(q)=(T^2-T)\ell(y)+T\ell(w)$.
Adding \eqref{eq:model} at $y^+$ to the projection inequality,
multiplying by $T^2$, and using $\ell(y)=h(y)-a$ and $\ell(w)\le h(w)$
yields
\begin{align}\label{eq:Vrec}
 V^+(w)\le{}&(1-1/T)V(w)+\tfrac S{2T}\norm{u-w}^2\nonumber\\
 &-T^2(1-1/T-1/8)[a+e(x,y)]
 -\tfrac S2T^2\norm{v-v^{\rm raw}}^2.
\end{align}
The two subtracted terms are nonnegative. Bound
$\norm{u-w}^2\le2(T-1)^2\norm{y-y^-}^2+2D^2$, maximize over $w$,
and divide by $T^2$. The norm estimate and the offset in $U$ each
contribute $SD^2/T^3$, giving
\begin{equation}\label{eq:Urec}
 U^+-U\le-U/T+(S/T)\norm{y-y^-}^2+2SD^2/T^3.
\end{equation}
\emph{Momentum displacement.} Choose $q=y$ in
\eqref{eq:dual-projection}, again add \eqref{eq:model} at $y^+$,
and use
$\norm{y-v}^2\le\theta^2\norm{y-y^-}^2-\norm{v-v^{\rm raw}}^2$.
Since $\ell(y)=h(y)-a$, adding $S\norm{y^+-y}^2/2$ and subtracting
the old value of $W$ gives
\begin{equation}\label{eq:Prec}
\begin{split}
 W^+-W\le{}&-\tfrac78[a+e(x,y)]
 -\tfrac S2(1-\theta^2)\norm{y-y^-}^2\\
 &-\tfrac S2\norm{v-v^{\rm raw}}^2.
\end{split}
\end{equation}

\emph{Combination.} Multiplying \eqref{eq:Prec} by four absorbs the
positive dual-displacement term in \eqref{eq:Urec}. Adding the two
estimates gives the change in $\E=U+4W$. Since $1-\theta^2\ge3/(2T)$,
\[
 \E^+-\E\le-U/T-2S\norm{y-y^-}^2/T+2SD^2/T^3
 \le-\E/(5T)+2SD^2/T^3,
\]
where the last step uses \eqref{eq:positive}.
\end{proof}

With $z$ held fixed, the contraction factor $1-1/(5T)$ in
\eqref{eq:frozen} turns the $O(T^{-3})$ error per step into a
cumulative $O(T^{-2})$ bound. In Algorithm~\ref{alg:main} the center
moves after each dual step, changing both $P$ and $\E_z$.
\paragraph{Center update}
The center update uses $x^+$ in place of $x^*(z)$ in the envelope
gradient $\nabla P(z)=R(z-x^*(z))$, then projects the new center onto
$\M$. The value errors bound the first approximation, and
Lemma~\ref{lem:center-projection} bounds the projection error.

\begin{lemma}[Envelope estimate for the projected center]\label{lem:center}
At an iteration let $s=\norm{x^+-z}$, $w=z+\gamma(x^+-z)$,
$z^+=\Pi_\M(w)$ and $\E^+=\E_z(x^+,y^+,y)$.
All projections are well defined, and
\begin{align}\label{eq:center}
 \norm{z^+-z}&\le2\gamma s,\\
 P(z^+)-P(z)&\le-3R\gamma s^2/16+4\gamma\E^+.\nonumber
\end{align}
\end{lemma}
\begin{proof}
Since $z\in\M$, \eqref{eq:near} gives $s\le2G/R$.
Lemma~\ref{lem:center-projection} proves the projection and displacement
claims and places all required segments in the neighborhood where $P$
has a $3R$-Lipschitz gradient.
The bound \eqref{eq:combined-distance} at the old center gives
$\norm{x^+-x^*(z)}^2\le8\E^+/R$.
The descent lemma with Lipschitz constant $3R$ and $\gamma\le1/6$ yields
\[
 P(w)-P(z)\le-R\gamma s^2/4+4\gamma\E^+.
\]
The correction segment from $w$ to $z^+$ lies within distance $2G/R$
of $\M$. On that segment, \eqref{eq:near} and the saddle representation
give $\norm{\nabla P}\le4G$. Hence
$P(z^+)-P(w)\le4G\gamma s^2/\rho\le R\gamma s^2/16$.
Combining this with the bound on $P(w)-P(z)$ proves \eqref{eq:center}.
\end{proof}

Updating the center also changes the approximation error. We control
this change by comparing the value functions at the two centers.
\begin{lemma}[Change in the potential function]\label{lem:transport}
Fix $(x,y,y^-,T)$. If the segment joining $z,z'$ lies in
$\{a:\dist(a,\M)\le32G/R\}$, then
\begin{equation}\label{eq:transport}
 \sqrt{\E_{z'}(x,y,y^-)}
 \le\sqrt{\E_z(x,y,y^-)}+4\sqrt R\norm{z'-z}.
\end{equation}
\end{lemma}
\begin{proof}
Use $U_z,W_z,u$ from \eqref{eq:potential-construction}.
At each center choose $w^*\in\operatorname*{argmax}_{w\in\Y}d(w,z)$ and a point $w$
attaining the maximum in $U_z$. Comparing with $w^*$ gives
\[
 U_z\ge A+\frac{S}{2T^2}\norm{u-w^*}^2+\frac{SD^2}{T^2}.
\]
The same comparison, now using maximality of $w$, yields
\begin{align*}
 P(z)-d(w,z)
 &\le\frac{SD}{T^2}\norm{u-w^*}+\frac{SD^2}{2T^2}\\
 &\le\frac{D\sqrt{2S}}T\sqrt{U_z}+\frac{SD^2}{2T^2}
 \le2U_z.
\end{align*}
Here the last inequality uses $U_z\ge SD^2/T^2$.
For each maximizing $w$, the center derivative of the expression
defining $U_z$ is $R(2x(y,z)-x-x(w,z))$. By quadratic growth,
\[
 R\norm{2x(y,z)-x-x(w,z)}
 \le2\sqrt{2RA}+2\sqrt{R[P(z)-d(w,z)]}
 \le4\sqrt{2RU_z}.
\]
Also $\nabla_z W_z=\nabla_z A=R(2x(y,z)-x-x^*(z))$, so
$\norm{\nabla_z W_z}\le2\sqrt{2RA}\le2\sqrt{2RW_z}$.

The maximum defining $U_z$ is Lipschitz on the center segment, and
its directional derivative at almost every point is that of a
maximizing function. This follows by comparing maximum values and
taking a convergent subsequence of maximizing points in the compact
set $\Y$. Integrating the bounds for $\sqrt{U_z+\zeta}$ and
$\sqrt{W_z+\zeta}$ and letting $\zeta\downarrow0$ gives
\[
 |\sqrt{U_{z'}}-\sqrt{U_z}|\le2\sqrt{2R}\norm{z'-z},\qquad
 |\sqrt{W_{z'}}-\sqrt{W_z}|\le\sqrt{2R}\norm{z'-z}.
\]
Finally, $\sqrt{\E_z}=\norm{(\sqrt{U_z},2\sqrt{W_z})}$.
The triangle inequality yields \eqref{eq:transport}, since
$\sqrt{(2\sqrt{2R})^2+(2\sqrt{2R})^2}=4\sqrt R$.
\end{proof}

\paragraph{Combined descent}
For the generated sequence, write
\[
 \begin{gathered}
 \E_k=\E_{z_k}(x_k,y_k,y_{k-1}),\qquad
 \E_{k+\frac12}=\E_{z_k}(x_{k+1},y_{k+1},y_k),\\
 \mathscr L_k=\mathscr L_{z_k}(x_k,y_k,y_{k-1}).
 \end{gathered}
\]
At the half step we evaluate the error after the primal and dual updates,
with the center still at $z_k$. The subsequent center update changes
both the envelope value and the error evaluated at the new center.
Grouping the changes by update gives
\begin{equation}\label{eq:three-changes}
\begin{split}
 \mathscr L_{k+1}-\mathscr L_k
 ={}&\underbrace{P(z_{k+1})-P(z_k)}_{\text{change in the envelope value}}\\
 &+\underbrace{\E_{k+\frac12}-\E_k}_{\text{primal and dual updates at fixed center}}\\
 &+\underbrace{\E_{k+1}-\E_{k+\frac12}}_{\text{change of center}}.
\end{split}
\end{equation}

\begin{proposition}[Descent of the full potential]\label{prop:full-descent}
Under the assumptions and parameter choices of Theorem~\ref{thm:main},
for every $k\ge0$,
\begin{equation}\label{eq:full-descent}
 \mathscr L_{k+1}-\mathscr L_k
 \le-\frac{Rb}{16T}\norm{x_{k+1}-z_k}^2
 -\frac{\E_k}{10T}+\frac{3SD^2}{T^3}.
\end{equation}
\end{proposition}
\begin{proof}
Put $s=\norm{x_{k+1}-z_k}$ and $\E^+=\E_{k+\frac12}$.
The three terms in \eqref{eq:three-changes} satisfy
\begin{align*}
 P(z_{k+1})-P(z_k)&\le-3R\gamma s^2/16+4\gamma\E^+,\\
 \E^+-\E_k&\le-\E_k/(5T)+2SD^2/T^3,\\
 \E_{k+1}-\E^+&\le16\sqrt R\gamma s\sqrt{\E^+}+64R\gamma^2s^2.
\end{align*}
The first two estimates are Lemmas~\ref{lem:center} and \ref{lem:frozen}.
For the third, square \eqref{eq:transport} and use
$\norm{z_{k+1}-z_k}\le2\gamma s$. The segment condition holds by
Lemma~\ref{lem:center-projection}. Young's inequality and $\gamma\le2^{-14}$ give
\[
 16\sqrt R\gamma s\sqrt{\E^+}\le R\gamma s^2/16+1024\gamma\E^+,
 \qquad64R\gamma^2s^2\le R\gamma s^2/16.
\]
Adding the three estimates therefore yields
\[
 \mathscr L_{k+1}-\mathscr L_k
 \le-R\gamma s^2/16-\E_k/(5T)+2SD^2/T^3+1028\gamma\E^+.
\]
Substitute \eqref{eq:frozen} and $\gamma=b/T$. Since $1028b\le1/10$,
the coefficient of $\E_k$ is at most $-1/(10T)$. The remaining error
is at most $(1+1028b/T)2SD^2/T^3\le3SD^2/T^3$.
This proves \eqref{eq:full-descent}.
\end{proof}

\paragraph{Stationarity and stopping}
Summing \eqref{eq:full-descent} bounds the average of
$\norm{x_{k+1}-z_k}^2+\E_k$, since $P\ge\min_\M\phi$. To identify
an iterate satisfying the requested tolerance, the algorithm needs a
bound it can evaluate. The recursion for $B_k$ in \eqref{eq:observer}
uses the fixed-center contraction and the observed center displacement.
Applying the descent argument to $P(z_k)+B_k$ will bound the average
of the computable quantities $Q_k$.

\begin{proposition}[Descent estimate for the stopping bound]\label{lem:scalar}
Under the assumptions and parameter choices of Theorem~\ref{thm:main},
if $B_0\ge\E_0$, then
\begin{equation}\label{eq:scalar-descent}
\begin{split}
 &[P(z_{k+1})+B_{k+1}]-[P(z_k)+B_k]\\
 &\qquad\le-\frac{Rb}{16T}\norm{x_{k+1}-z_k}^2
 -\frac{B_k}{10T}+\frac{3SD^2}{T^3}.
\end{split}
\end{equation}
Consequently, with $\Delta_0$ from Theorem~\ref{thm:main} and
$C$ from \eqref{eq:constants},
\begin{equation}\label{eq:scalar-average}
 \min_{0\le k<N}Q_k\le\frac1N\sum_{k=0}^{N-1}Q_k
 \le C\left(\frac{T\Delta_0}{N}+\frac1{T^2}\right).
\end{equation}
\end{proposition}
\begin{proof}
Induction using \eqref{eq:frozen}, \eqref{eq:transport}, and
\eqref{eq:observer} gives $\E_k\le B_k$ and $\E_{k+\frac12}\le B_{k+\frac12}$.
Write $B^+=B_{k+\frac12}$ and $s=\norm{x_{k+1}-z_k}$.
The recursion \eqref{eq:observer} gives the fixed-center bound with
equality and gives $\sqrt{B_{k+1}}-\sqrt{B^+}=4\sqrt R\norm{z_{k+1}-z_k}$.
Lemma~\ref{lem:center} gives the same proximal decrease with $B^+$ since
$\E_{k+\frac12}\le B^+$. These are the three inequalities used in
Proposition~\ref{prop:full-descent}, with $B$ in place of $\E$.
Adding them with the same coefficients proves \eqref{eq:scalar-descent}.
Summing, using $P\ge\min_\M\phi$ and $B_k\ge0$, bounds the averages
of $s^2$ and $B_k$. Finally
$Q_k\le s^2+B_k+2SD^2/T^3$ and the fixed choice of $C$ give
\eqref{eq:scalar-average}.
\end{proof}

\begin{lemma}[Initialization and iterate residuals]\label{lem:polish}
The initialization \eqref{eq:local-init} satisfies $B_0\ge\E_0$.
Both GS residuals at $(x_{k+1},y_{k+1})$ and the OS residual
$\norm{\nabla P(x_{k+1})}$ are at most $\sqrt{CQ_k}$.
Independently of the scalar recursion, each squared residual is bounded by
\begin{equation}\label{eq:iterate-residual-bound}
 C\bigl(\norm{x_{k+1}-z_k}^2+\E_k+\E_{k+\frac12}\bigr).
\end{equation}
\end{lemma}
\begin{proof}
For initialization, set $r=x(y_0,z_0)$. Since $z_0=x_0$, the ambient
Taylor bound and optimality of $r$ give
\[
 e_{z_0}(x_0,y_0)\le\frac{\norm{F_x(x_0,y_0)}^2}{2(R-L_x)},\qquad
 \norm{r-x_0}\le\frac{2\norm{F_x(x_0,y_0)}}{R-L_x}.
\]
Concavity and \eqref{eq:dual-gradient} then imply
\[
 P(z_0)-d(y_0,z_0)
 \le D\norm{F_y(x_0,y_0)}+DL_{xy}\norm{r-x_0}.
\]
At initialization the maximum in \eqref{eq:energies} is at most
$SD^2/(2T^2)$, and the momentum displacement vanishes. These estimates
give $\E_0\le B_0$ for \eqref{eq:local-init}.

For the residuals, abbreviate $x=x_k$, $x^+=x_{k+1}$, $y=y_k$,
$y^+=y_{k+1}$, $v=v_k$, and $z=z_k$.
Quadratic growth and the nonnegative terms in \eqref{eq:energies} give
\[
 \norm{x-x(y,z)}\le\frac{2\sqrt{\E_k}}{\sqrt{5R}},\qquad
 \norm{v-y}\le\sqrt{\frac{\E_k}{2S}},\qquad
 \norm{y^+-y}\le\sqrt{\frac{\E_{k+\frac12}}{2S}}.
\]
Compare $x^+=T_{v,z}(x)$ with $T_{y,z}(x)$ and then with
$x(y,z)=T_{y,z}(x(y,z))$. Contraction and projection Lipschitz continuity
yield
\begin{align*}
 \norm{x^+-x}
 &\le(1+2L_x/R)\norm{x-x(y,z)}+(2L_{xy}/R)\norm{v-y}\\
 &\le2\sqrt{\E_k/R},\qquad
 \norm{y^+-v}\le\sqrt{(\E_k+\E_{k+\frac12})/S}.
\end{align*}
The last line uses $L_x/R\le1/32$, $L_{xy}^2/(RS)\le1/8$,
and Cauchy--Schwarz. The projection optimality conditions give
\[
 F_x(x,v)+R(x^+-z)\perp T_{x^+}\M,\qquad
 F_y(x^+,v)-S(y^+-v)\in N_\Y(y^+).
\]
These conditions bound the two GS residuals by
\begin{align*}
 \norm{\grad F(x^+,y^+)}
 &\le R\norm{x^+-z}+L_x\norm{x^+-x}+L_{xy}\norm{y^+-v},\\
 \dist(0,-F_y(x^+,y^+)+N_\Y(y^+))
 &\le(L_y+S)\norm{y^+-v}.
\end{align*}
For the OS residual at the same $x^+$, \eqref{eq:combined-distance}
gives $\norm{x^+-x^*(z)}\le\sqrt{8\E_{k+\frac12}/R}$.
The center sensitivity in Lemma~\ref{lem:envelope} gives
$\norm{x^*(z)-x^*(x^+)}\le2\norm{x^+-z}$. Hence
\[
 \norm{\nabla P(x^+)}=R\norm{x^+-x^*(x^+)}
 \le \sqrt{8R\E_{k+\frac12}}+2R\norm{x^+-z}.
\]
These bounds prove \eqref{eq:iterate-residual-bound} for the choice
of $C$ below. Moreover, \eqref{eq:observer} implies
$\E_k\le B_k\le(10/9)B_{k+\frac12}$ and
$\E_{k+\frac12}\le B_{k+\frac12}$. Hence
\[
 \norm{x^+-x}\le3\sqrt{B_{k+\frac12}/R},\qquad
 \norm{y^+-v}\le2\sqrt{B_{k+\frac12}/S}.
\]
Cauchy--Schwarz bounds the squared primal residual by
\[
 \left(R^2+\frac{18L_x^2}R+\frac{8L_{xy}^2}S\right)Q_k,
\]
the squared dual residual by $4(L_y+S)^2Q_k/S$, and the squared
OS residual by $(4R^2+8R)Q_k$.

These bounds and \eqref{eq:scalar-average} hold with
\begin{equation}\label{eq:constants}
 C=100\left[1+R^2+SD^2+\frac{1+SD^2}{Rb}
       +\frac{L_x^2}{R}+\frac{L_{xy}^2+(L_y+S)^2}{S}\right].
\end{equation}
For the average bound, the reciprocals of the descent coefficients in
\eqref{eq:scalar-descent} are $16/(Rb)$ and $10$.
Summation and $Q_k\le\norm{x_{k+1}-z_k}^2+B_k+2SD^2/T^3$
give coefficients at most $10+16/(Rb)$ for $T\Delta_0/N$ and
$SD^2(32+48/(Rb))$ for $T^{-2}$. Both are bounded by $C$.
The same $C$ bounds the three residual coefficients above.
\end{proof}

\begin{proof}[Proof of Theorem~\ref{thm:main}]
\emph{Iteration-budget bound.}
Lemmas~\ref{lem:response} and \ref{lem:center} give unique primal and
center projections. Both dual projections are unique because $\Y$ is closed and convex.
Lemma~\ref{lem:polish} gives $\mathcal R_k^2\le CQ_k$.
Combining this estimate with \eqref{eq:scalar-average} proves
\eqref{eq:budget-bound}. The bound $B_0$ is independent of $T$, so
$\Delta_0$ is fixed as accuracy varies. The scalar recursion may be
used just in the analysis for the iteration-budget statement.

\emph{Stopping guarantee.} Lemma~\ref{lem:polish} establishes
$B_0\ge\E_0$ and bounds the output residuals by $\sqrt{CQ_k}$.
For $T$ and $N_*$ in \eqref{eq:firsthit-T}--\eqref{eq:firsthit-N},
\eqref{eq:scalar-average} gives
\[
 \frac C{N_*}\sum_{k<N_*}Q_k
 \le C^2\left(\frac{T\Delta_0}{N_*}+\frac1{T^2}\right)
 \le\frac{\varepsilon^2}{2}+\frac{\varepsilon^2}{4}.
\]
At least one $k<N_*$ therefore satisfies $CQ_k\le\varepsilon^2$.
For fixed data, $T=O(\varepsilon^{-1})$ as $\varepsilon\downarrow0$,
which gives the asserted complexity.
Initialization evaluates $F_x$ and $F_y$ at $(x_0,y_0)$. Iteration $k$
evaluates $F_x(x_k,v_k)$ and then $F_y(x_{k+1},v_k)$, and projects
twice onto each feasible set.
Returning the generated iterate in \eqref{eq:terminal-output} gives
the stated oracle counts.
\end{proof}

For a singleton dual set, the additive error vanishes and $T=2$ suffices.
The same descent estimate then gives $O(\varepsilon^{-2})$ complexity.

\begin{proposition}[Fixed points of the iteration]\label{prop:fixedpoints}
For every fixed $T\ge2$ and positive $\gamma=b/T$, the fixed states of
the $(x,y,y^-,z)$ update are exactly $(x,y,y,x)$ with
$P_{T_x\M}F_x(x,y)=0$ and $F_y(x,y)\in N_\Y(y)$.
\end{proposition}
\begin{proof}
At a fixed state, $y^-=y$, $v=y$, $x^+=x$, and $z^+=z$.
The center projection implies $x-z\perp T_z\M$. Applying
\eqref{eq:normal} and using $\norm{x-z}\le2G/R<\rho$ gives
$\norm{x-z}^2\le\norm{x-z}^3/(2\rho)$, hence $x=z$.
The two gradient projections now give the stated stationarity conditions.
Conversely these conditions make $-F_x(x,y)/R$ a normal vector of length
less than $\rho$. The normal-tube property fixes the primal projection;
the dual projection and center update are also fixed.
\end{proof}
\section{Numerical experiments}\label{sec:robustdnn}
The first experiment compares the stopping bound with the measured
stationarity residuals on the unit circle. The second compares clean
and adversarial test accuracy in orthogonally constrained network training.
\subsection{Stationarity on the unit circle}\label{sec:circle}
Let $\M$ be the unit circle, $\Y=[-1,1]$, and
\[
 F(x,y)=x_2+x_1y-\tfrac14(2+x_2)y^4 .
\]
The dual objective is concave, with zero second derivative at $y=0$.
Its maximizer is the real cube root $y^*(x)=\sqrt[3]{x_1/(2+x_2)}$.
Substitution gives
\[
 \phi(x)=x_2+\frac{3|x_1|^{4/3}}{4(2+x_2)^{1/3}} .
\]
To measure the OS residual at each reported $x$, we minimize
$\phi(a)+R\norm{a-x}^2/2$ over the circle. Every minimizer lies within
chord distance $2G/R$ of $x$ by \eqref{eq:near} and \eqref{eq:regularized-duality}.
Writing the angular displacement as $t$, the corresponding interval is
$|t|\le2\arcsin(G/R)$. For fixed $y$, the angular second derivative of
the regularized loss is at least $R\cos t-G$, which has a positive
lower bound on this arc for the parameters below. The maximum over
$y$ preserves strong convexity with the same lower bound. We locate
the zero of the angular derivative by 50 bisection steps and evaluate
the envelope-gradient norm as $2R|\sin(t/2)|$.

We start at $x_0=z_0=(1,0)$ and $y_{-1}=y_0=0$.
We use $\rho=0.9$, $G=2$, $L_x=0$, $L_y=10$, $L_{xy}=2$, $R=160$
and $S=11$. These bounds hold, for example, on
$\{\norm{x}<1.1,\ |y|<1.01\}$. With $T=4$ and $b=2^{-14}$,
Algorithm~\ref{alg:main} has $\theta=3/4$ and $\gamma=2^{-16}$.
For comparison we test $\gamma=1/8$, a stepsize beyond the range of
Theorem~\ref{thm:main}, both with momentum and with $\theta=0$.
All runs use the same gradient and projection budget.

\begin{table}[!htbp]
\centering\small
\caption{Residuals at the generated pair after $N$ iterations on the unit
circle. GS is the larger of the two residuals in \eqref{eq:GS}.
The last column reports the stopping bound $\sqrt{CQ_{N-1}}$ for the
parameters covered by Theorem~\ref{thm:main}.}
\label{tab:circle}
\begin{tabular*}{\textwidth}{@{\extracolsep{\fill}}llrrrrr@{}}
\toprule
& & \multicolumn{2}{c}{$N=2{,}000$} & \multicolumn{3}{c}{$N=10{,}000$}\\
\cmidrule(lr){3-4}\cmidrule(l){5-7}
$\gamma$ & $\theta$ & GS & OS & GS & OS & Bound\\
\midrule
$2^{-16}$ & $3/4$ & 0.905 & 0.909 & 0.906 & 0.910 & $9.13\times10^3$\\
$1/8$ & $3/4$ & 0.374 & 0.359 & $1.57\times10^{-5}$ & $6.73\times10^{-5}$ & ---\\
$1/8$ & $0$   & 0.382 & 0.349 & $7.78\times10^{-4}$ & $1.43\times10^{-3}$ & ---\\
\bottomrule
\end{tabular*}
\end{table}

At the stepsize $\gamma=2^{-16}$, the theoretical bound after 10,000
iterations is $9.13\times10^3$, while the measured GS and OS residuals
are $0.906$ and $0.910$ (Table~\ref{tab:circle}). At $\gamma=1/8$,
momentum gives a smaller GS residual at both budgets. Its effect on OS
depends on the budget. At 2,000 iterations the OS residual is $0.359$
with momentum and $0.349$ without it. At 10,000 iterations these values
are $6.73\times10^{-5}$ and $1.43\times10^{-3}$, respectively.

\subsection{Orthogonally constrained neural networks}
We use the class-weighted robust training problem
of~\cite[Section~4.3]{smMGDA}. Given training images and labels $(a_i,b_i)$,
let $A_j(a_i;x)$ be a perturbation targeting class $j$ at network weights
$x$. With cross-entropy loss $\ell$ and classifier $f_x$, the problem is
\begin{equation}\label{eq:robustdnn-objective}
 \min_{x\in\mathcal X}\max_{y\in\Delta_C}
 \frac1N\sum_{i=1}^N\sum_{j=1}^C
 y_j\,\ell\bigl(f_x(A_j(a_i;x)),b_i\bigr),
 \qquad \Delta_C=\{y\ge0:\mathbf1^Ty=1\}.
\end{equation}
The objective is linear in the class weights $y$. The feasible set
$\mathcal X$ is a product of Stiefel manifolds for the unfolded
convolutional and dense weight matrices and Euclidean spaces for
biases and normalization parameters.

We use a stochastic variant for training. On each batch used to
generate perturbations, five projected gradient steps produce each
class-targeted image within the $L_\infty$ ball around the original
image and the pixel domain $[0,1]^d$. For a batch $I$ of perturbed
images $\tilde a_{ij}$, the network update differentiates
\[
 \frac1{|I|}\sum_{i\in I}\sum_{j=1}^C y_j\,
 \ell\bigl(f_x(\tilde a_{ij}),b_i\bigr).
\]
with respect to $x$, holding the perturbed images fixed.

We compare the proposed method with RGDA and MGDA on MNIST, FashionMNIST,
CIFAR-10, and the first twenty fine classes of CIFAR-100. Each method
is trained for 100 epochs. Huang and Gao~\cite{RGDA} give deterministic and
stochastic descent--ascent methods. The MGDA baseline in~\cite{smMGDA}
sets the smoothing and center-update parameters of their method to zero.

We report clean test accuracy and test accuracy under two attacks.
PGD40 takes forty projected gradient steps~\cite{MadryPGD}, and FGSM
takes one gradient-sign step~\cite{GoodfellowFGSM}. In both cases the
$L_\infty$ radius bounds the change in each pixel.
Table~\ref{tab:robustdnn-results} reports all three radii for each dataset.

\begin{table}[!htbp]
\centering\small
\caption{Test accuracy (\%) on clean images and under PGD40 and FGSM.
Boldface marks the highest accuracy for each dataset and test condition.
The CIFAR-100 subset comprises the first twenty fine classes.}
\label{tab:robustdnn-results}
\renewcommand{\arraystretch}{0.90}
\setlength{\tabcolsep}{4pt}
\begin{tabular*}{\textwidth}{@{\extracolsep{\fill}}lrrrrrrr@{}}
\toprule
\multicolumn{8}{c}{MNIST}\\
\midrule
Method & Clean & \multicolumn{3}{c}{PGD\textsuperscript{40} $L_\infty$}
& \multicolumn{3}{c}{FGSM $L_\infty$}\\
\cmidrule(lr){3-5}\cmidrule(lr){6-8}
& & $0.1$ & $0.2$ & $0.3$ & $0.1$ & $0.2$ & $0.3$\\
\midrule
RGDA & 97.81 & 92.57 & 72.33 & \textbf{22.49} & 93.76 & 85.56 & 70.43\\
MGDA & 97.91 & 92.79 & 71.92 & 16.18 & 94.06 & 86.20 & \textbf{71.48}\\
Proposed method & \textbf{98.00} & \textbf{92.98} & \textbf{73.13} & 20.08 & \textbf{94.22} & \textbf{86.27} & 70.72\\
\midrule
\addlinespace[2pt]
\multicolumn{8}{c}{FashionMNIST}\\
\midrule
Method & Clean & \multicolumn{3}{c}{PGD\textsuperscript{40} $L_\infty$}
& \multicolumn{3}{c}{FGSM $L_\infty$}\\
\cmidrule(lr){3-5}\cmidrule(lr){6-8}
& & $0.05$ & $0.1$ & $0.15$ & $0.05$ & $0.1$ & $0.15$\\
\midrule
RGDA & 86.93 & 73.57 & 52.91 & \textbf{29.11} & \textbf{77.13} & 66.40 & \textbf{55.09}\\
MGDA & 86.91 & \textbf{73.78} & \textbf{53.24} & 29.05 & 76.92 & 66.02 & 54.63\\
Proposed method & \textbf{86.98} & 73.21 & 52.46 & 27.88 & 76.75 & \textbf{66.44} & 54.68\\
\midrule
\addlinespace[2pt]
\multicolumn{8}{c}{CIFAR-10}\\
\midrule
Method & Clean & \multicolumn{3}{c}{PGD\textsuperscript{40} $L_\infty$}
& \multicolumn{3}{c}{FGSM $L_\infty$}\\
\cmidrule(lr){3-5}\cmidrule(lr){6-8}
& & $0.005$ & $0.01$ & $0.015$ & $0.005$ & $0.01$ & $0.015$\\
\midrule
RGDA & 63.84 & 51.43 & 39.22 & 28.30 & 52.01 & 41.87 & 33.30\\
MGDA & 63.19 & 50.63 & 38.97 & 28.07 & 51.32 & 41.59 & 33.23\\
Proposed method & \textbf{65.08} & \textbf{52.17} & \textbf{39.61} & \textbf{28.40} & \textbf{53.08} & \textbf{42.74} & \textbf{33.37}\\
\midrule
\addlinespace[2pt]
\multicolumn{8}{c}{CIFAR-100 (first twenty classes)}\\
\midrule
Method & Clean & \multicolumn{3}{c}{PGD\textsuperscript{40} $L_\infty$}
& \multicolumn{3}{c}{FGSM $L_\infty$}\\
\cmidrule(lr){3-5}\cmidrule(lr){6-8}
& & $0.005$ & $0.01$ & $0.015$ & $0.005$ & $0.01$ & $0.015$\\
\midrule
RGDA & 31.80 & 27.45 & 22.85 & 18.65 & 27.60 & 23.75 & 20.00\\
MGDA & 40.10 & 33.80 & 28.05 & 22.45 & 34.10 & 29.00 & 24.10\\
Proposed method & \textbf{41.35} & \textbf{34.60} & \textbf{29.60} & \textbf{24.60} & \textbf{34.90} & \textbf{30.60} & \textbf{26.60}\\
\bottomrule
\end{tabular*}
\end{table}

\FloatBarrier
On CIFAR-10 and the twenty-class CIFAR-100 subset, the proposed method
has the highest reported accuracy on clean test images and at every
tested radius under both attacks. Its clean accuracy exceeds that of the
better baseline by $1.24$ and $1.25$ percentage points, respectively.



\FloatBarrier
\section{Conclusions}\label{sec:discussion}
We developed a single-loop projected descent--ascent method for smooth
nonconvex--concave minimax problems on compact embedded manifolds.
The method keeps every primal iterate on the manifold. We proved that
its stopping rule returns an $\varepsilon$-game-stationary pair $(x,y)$
within $O(\varepsilon^{-3})$ iterations and that the same $x$ is
$\varepsilon$-optimization-stationary. We measured both stationarity
residuals on the unit circle and tested a stochastic version of the
method in neural-network training with orthogonality constraints.
\section*{Acknowledgments}
Generative artificial intelligence tools were used to assist in the exploratory
development, checking, and exposition of mathematical proofs, as well as the implementation of
numerical experiments. The authors independently verified, critically assessed, and revised all
arguments, and retain full responsibility for the mathematical content and the final manuscript.
\bibliographystyle{minimax}
\bibliography{minimax}
\end{document}